\documentclass[a4paper,12pt]{amsart}

\usepackage{amsmath,amssymb,upgreek,xcolor}
\usepackage[colorlinks=true,linkcolor=magenta,citecolor=cyan,urlcolor=olive]{hyperref}
\usepackage{cleveref}
\usepackage[top=2cm,bottom=2cm,left=3cm,right=3cm]{geometry}

\usepackage{fontspec,unicode-math}
\numberwithin{equation}{section}
\newtheorem{theorem}{Theorem}[section]
\newtheorem{lemma}[theorem]{Lemma}
\newtheorem{corollary}[theorem]{Corollary}
\newtheorem{proposition}[theorem]{Proposition}
\theoremstyle{definition}
\newtheorem{definition}[theorem]{Definition}

\newcommand{\R}{\mathbb R}
\newcommand{\dd}{\mathrm d}
\renewcommand{\i}{\mathrm i}
\newcommand{\e}{\mathrm e}
\DeclareMathOperator{\arcosh}{arcosh}

\title[Imaginary powers on ax+b groups]{Sharp weak-type bounds for imaginary powers of the distinguished Laplacian on $ax+b$ groups}
\author[Y. Yang]{Yufeng Yang}
\address{Yufeng Yang, Department of Mathematics, Sun Yat-sen University, Guangzhou, 510275, P. R. China}
\email{\href{mailto:yangyf57@mail2.sysu.edu.cn}{yangyf57@mail2.sysu.edu.cn}}
\date{}
\thanks{The author used OpenAI Codex to help check the proofs and revise the English exposition.}

\hypersetup{pdftitle={Sharp weak-type bounds for imaginary powers of the distinguished Laplacian on ax+b groups},
  pdfauthor={Yufeng Yang}}

\begin{document}

\begin{abstract}
This paper studies the imaginary powers of the distinguished Laplacian $L_n$
on the $ax+b$ group $G_n=\R^{n-1}\rtimes\R_+$ endowed with the right Haar
measure. We show that for every $n\ge2$, the weak type $(1,1)$ norm of
$L_n^{\i s}$ is of order $(1+|s|)^{n/2}$, as in the case of the Laplacian
on $\R^n$. Comparing this with the estimate obtained from the multiplier
theorem of Hebisch and Steger [Math. Z. 245 (2003)], we improve the
exponent by $\varepsilon$ for $n\ge3$ and by $1/2+\varepsilon$ for
$n=2$, where $\varepsilon>0$ is arbitrary. In dimension two, we obtain
the exponent $1$ by using the oscillation in the Abel integral and
choosing the numbers of horizontal and vertical subdivisions separately.
\end{abstract}

\maketitle

\section{Introduction}
For $n\ge2$, let $G_n=\R^{n-1}\rtimes\R_+$. We identify the $ax+b$ group
$G_n$ with the upper half-space $\R^{n-1}\times\R_+$, where the product
of two elements and the right Haar measure are given by
\begin{equation}
\label{eq:1-1}
(x,a)\cdot(y,b)=(x+ay,ab),\qquad \dd\rho(x,a)=\frac{\dd x\,\dd a}{a}.
\end{equation}
The distinguished Laplacian on $G_n$ is defined by
\begin{equation}
\label{eq:1-2}
L_n=-\sum_{j=1}^{n-1}(a\partial_{x_j})^2-(a\partial_a)^2,
\end{equation}
which we consider as a nonnegative self-adjoint operator on $L^2(G_n,\rho)$.
For a measurable function $f$ on $G_n$, define its $L^{1,\infty}(G_n)$
quasi-norm by
\[
\|f\|_{1,\infty}=\sup_{\alpha>0}\alpha\rho\{X\in G_n:|f(X)|>\alpha\}.
\]
For every $s\in\R$, we can define $L_n^{\i s}$ on $L^2(G_n)$ by the
spectral theorem. Here we are interested in how the weak type $(1,1)$ norm
of $L_n^{\i s}$, i.e., its norm from $L^1(G_n)$ to $L^{1,\infty}(G_n)$,
depends on $s$.

Hebisch and Steger \cite[Theorem~2.4]{ref1} obtained a multiplier theorem
for $L_n$. Following Liu, Vallarino and Yang \cite[(5.15)--(5.20)]{ref3},
we state their estimate in terms of the dilations of the multiplier at
low and high frequencies. Note that in the
proof of \cite[Theorem~2.4]{ref1}, we have $F(L_n)=\sum_j F_j(2^jL_n)$,
where $F_j(u)=F(2^{-j}u)\varphi(u)$. Thus the dilation parameter for
$F$ is the reciprocal of the one for $L_n$ in
\cite[Theorem~6.1]{ref1}. For a proof of the localized estimates using the
wave equation, see also M\"uller and Thiele \cite[Corollary~6.5]{ref5}.

Let $\varphi\in C_c^\infty((1/2,2))$ be a nonnegative function such that
$\sum_{j\in\mathbb Z}\varphi(2^ju)=1$ for every $u>0$. Define
$\chi(u)=\varphi(u^2)$ for $u>0$ and $\chi(u)=0$ otherwise. For a bounded
Borel function $m$ on $\R_+$, taking $F(\lambda)=m(\sqrt\lambda)$ and
making a change of variables on the support of $\varphi$, we obtain
\begin{equation}
\label{eq:1-multest}
\begin{aligned}
\|m(\sqrt{L_n})\|_{1\to1,\infty}
\lesssim_{n,\varepsilon,\chi}
&\sup_{0<t\le1}\|\chi\,m(t\,\cdot)\|_{H^{3/2+\varepsilon}(\R)}\\
 &+\sup_{t\ge1}\|\chi\,m(t\,\cdot)\|_{H^{\max\{3,n\}/2+\varepsilon}(\R)},\qquad\varepsilon>0,
\end{aligned}
\end{equation}
where $H^\sigma(\R)$ denotes the $L^2$-Sobolev space of order $\sigma$.
Now take $m(u)=u^{2\i s}$. Then $m(\sqrt{L_n})=L_n^{\i s}$ and for
every $\sigma\ge0$, we have
\[
\sup_{t>0}\|\chi\,m(t\,\cdot)\|_{H^\sigma}
\lesssim_{\chi,\sigma}(1+|s|)^\sigma .
\]
Indeed, since $|t^{2\i s}|=1$, it suffices to estimate the Sobolev norm of
$\chi(u)u^{2\i s}$. For nonnegative integers $\sigma$, the estimate follows
by differentiation, and the general case follows by interpolation.
Substituting the above estimate into \eqref{eq:1-multest}, we obtain for
every $s\in\R$,
\[
\|L_n^{\i s}\|_{1\to1,\infty}
\lesssim_{n,\varepsilon}(1+|s|)^{\max\{n,3\}/2+\varepsilon},
\qquad \varepsilon>0.
\]

It is natural to ask what the best possible exponent of $1+|s|$ is in the
above inequality. In the present paper, we prove the following result.
\begin{theorem}
\label{res:1-1}
For any fixed integer $n\ge2$, we have
\begin{equation}
\label{eq:1-3}
\|L_n^{\i s}\|_{1\to1,\infty}
\asymp(1+|s|)^{n/2},\qquad s\in\R.
\end{equation}
In particular, for $n=2$, the best possible exponent of $1+|s|$ is $1$.
\end{theorem}

For the Laplace operator on $\R^n$, Sikora and Wright \cite{ref6} showed
that the weak type $(1,1)$ norm of $(-\Delta_{\R^n})^{\i s}$ is comparable
to $(1+|s|)^{n/2}$. Thus, by Theorem~\ref{res:1-1}, we have the same
growth on $G_n$ as on $\R^n$. Comparing our result with the estimate
obtained from \eqref{eq:1-multest}, we see that for $n\ge3$ we can remove
$\varepsilon$ from the exponent, while for $n=2$ we can reduce the exponent
from $3/2+\varepsilon$ to $1$.

We briefly describe how to obtain the upper estimate. Applying the heat
kernel formulas in \cite[Proposition~2.1]{ref4}, we first give an explicit
expression for the kernel of $L_n^{\i s}$. When $n=2$, we make use of
the oscillation in the Abel integral to obtain an additional factor
$(r/(1+|s|))^{1/2}$ for $1\le r\le1+|s|$, where $r$ is the hyperbolic
distance between the two points. We then consider the dyadic rectangles
constructed in \cite[Lemma~2.2]{ref3}. For $n\ge3$, we divide each side
of a rectangle into the same number of parts. For $n=2$, we choose the
numbers of subdivisions in the horizontal and vertical directions separately.
As the vertical enlargement varies with the rectangle, we also adjust the
level at which we select the rectangles. In this way we can control both
the number of subrectangles and the measure of the exceptional set.

\section{Preliminaries}
In this section, we first recall some basic facts about $G_n$ and then
derive the kernel estimates for $L_n^{\i s}$. We also give a sufficient
condition for an operator to be of weak type $(1,1)$, which will be used
in the proof of Theorem~\ref{res:1-1}. Throughout the proof, we write
$d=n-1$ and $S=1+|s|$.

\subsection{Basic analysis on \texorpdfstring{$G_n$}{Gn}}
\label{sec:basic-analysis}
Let $X=(x,a)$, $Y=(y,b)\in G_n$ and denote the identity of $G_n$ by
$o=(0,1)$. By \eqref{eq:1-1}, we have $X^{-1}=(-a^{-1}x,a^{-1})$.
Denote by $\lambda$ and $\delta$ the left Haar measure and the modular
function of $G_n$, respectively. Then
\[
\dd\lambda(X)=a^{-n}\,\dd x\,\dd a,\qquad
\delta(X)=a^{-d},\qquad \dd\lambda(X)=\delta(X)\,\dd\rho(X).
\]
Note that the mapping $X\mapsto X^{-1}$ interchanges the left and right
Haar measures. For $Z=(z,c)\in G_n$, since $ZX=(z+cx,ca)$, we have
$\dd\rho(ZX)=c^d\,\dd\rho(X)$. For two functions $f$ and $k$ on $G_n$,
we write their convolution, whenever it is defined, as
\[
(f*k)(X)=\int f(XH^{-1})k(H)\,\dd\rho(H)
       =\int f(Y)k(Y^{-1}X)\,\dd\lambda(Y).
\]
Here the second equality follows from the change of variables $H=Y^{-1}X$.
Thus, for the operator $f\mapsto f*k$, its integral kernel with respect to
the right Haar measure is given by
\begin{equation}
\label{eq:group-two-point-kernel}
K(X,Y)=\delta(Y)k(Y^{-1}X).
\end{equation}
Notice that $(ZY)^{-1}(ZX)=Y^{-1}X$. It follows from
\eqref{eq:group-two-point-kernel} that $K(ZX,ZY)=c^{-d}K(X,Y)$.
Combining this identity with $\dd\rho(ZX)=c^d\,\dd\rho(X)$, we see that
a simultaneous left translation of the variables does not affect the
integrals of the absolute differences of the kernels considered below.

We endow $G_n$ with the left invariant metric $a^{-2}(\dd x^2+\dd a^2)$.
The corresponding volume measure is $\lambda$. Denote by $r(X,Y)$ the
hyperbolic distance between $X$ and $Y$. Then
\begin{equation}
\label{eq:group-hyperbolic-distance}
\cosh r(X,Y)=\frac{|x-y|^2+a^2+b^2}{2ab}.
\end{equation}
In particular, we have $|\log(a/b)|\le r(X,Y)$. By
\eqref{eq:group-hyperbolic-distance}, for any $\eta>0$, the hyperbolic ball
$B(Y,\eta)$ can be written as the Euclidean ball
\[
|x-y|^2+(a-b\cosh\eta)^2<b^2\sinh^2\eta.
\]
When $0<\eta\le1$, we have $a\asymp b$ for every $X\in B(Y,\eta)$,
which implies that $\rho(B(Y,\eta))\asymp_n b^d\eta^n$.
On the other hand, using hyperbolic polar coordinates with center $o$,
the radial part of $\dd\lambda$ is $(\sinh w)^d\,\dd w$, where $w=r(X,o)$.
Since $a\asymp1$ on $B(o,1)$, for any nonnegative measurable function $g$
supported in $(0,1]$, we obtain
\[
\int_{G_n}g(r(X,o))\,\dd\rho(X)\asymp_n
\int_0^1 g(w)w^{n-1}\,\dd w.
\]
For convenience, we write $\mathcal V_b=b\partial_b$.
Then $b\partial_{y_j}$, $1\le j\le d$, together with $\mathcal V_b$,
form an orthonormal frame at $Y$.

We next consider the $L^2$ norm of $L_n^{\i s}$. Recall that the quadratic
form associated with $L_n$ is the closure of the form
\[
\int_{G_n}\left(|a\partial_a f|^2+
      \sum_{j=1}^{d}|a\partial_{x_j}f|^2\right)\,\dd\rho,
\qquad f\in C_c^\infty(G_n).
\]
If $f\in L^2(\rho)$ belongs to the kernel of $L_n$, then the above form
vanishes at $f$. Thus all the first order weak derivatives of $f$ vanish
and $f$ is a constant almost everywhere. Since $\rho(G_n)=\infty$, we have
$f=0$. This shows that the spectral projection of $L_n$ at $0$ is zero.
Consequently, by the spectral theorem, $L_n^0=I$ and
\begin{equation}
\label{eq:group-imaginary-power-l2}
\|L_n^{\i s}\|_{2\to2}=1,\qquad s\in\R.
\end{equation}

Finally, let $\Delta_{\mathbb H^n}$ be the nonnegative Laplacian on the
real hyperbolic space $\mathbb H^n$. Note that
$\Delta_{\mathbb H^n}=L_n+d\,a\partial_a$ and that multiplication by
$\delta^{-1/2}=a^{d/2}$ gives a unitary operator from $L^2(\rho)$ onto
$L^2(\lambda)$. By a direct calculation using \eqref{eq:1-2}, we have
\begin{equation}
\label{eq:group-hyperbolic-conjugation}
L_n=\delta^{1/2}\bigl(\Delta_{\mathbb H^n}-d^2/4\bigr)\delta^{-1/2}.
\end{equation}

\subsection{Exact kernels and radial estimates}
We first derive the integral kernel of $L_n^{\i s}$. For convenience, let
$h=(n-1)/2$ and, for $s\ne0$, put
\begin{equation}
\label{eq:2-1}
D=-\frac1{\sinh r}\frac{\dd}{\dd r},\qquad \alpha=1+2\i s,\qquad
C_s=\frac{4^{\i s}\Gamma(1/2+\i s)}{\sqrt{\uppi}\,\Gamma(-\i s)}.
\end{equation}
For $X=(x,a)$ and $Y=(y,b)$ with $X\ne Y$, we write
\begin{equation}
\label{eq:2-2}
K_{n,s}(X,Y)=(ab)^{-h}\Phi_{n,s}(r)=(ab\sinh r)^{-h}f_{n,s}(r),
\qquad r=r(X,Y),
\end{equation}
where $f_{n,s}(r)=(\sinh r)^h\Phi_{n,s}(r)$. Applying the heat kernel formulas,
we obtain the following expressions for $\Phi_{n,s}$ in odd and even dimensions,
respectively.

\begin{lemma}[Exact kernel formulas]
\label{res:2-1}
For any integer $m\ge1$ and $r>0$, we have
\begin{gather}
\label{eq:2-3}
\Phi_{2m+1,s}(r)=\frac{C_s}{(2\uppi)^m}D^m r^{-\alpha},\\
\label{eq:2-4}
\Phi_{2m,s}(r)=\frac{C_s}{\sqrt{\uppi}(2\uppi)^{m-1/2}}
\int_r^\infty\frac{\sinh t}{\sqrt{\cosh t-\cosh r}}D^m t^{-\alpha}\,\dd t.
\end{gather}
Moreover, the constant $C_s$ satisfies
\begin{equation}
\label{eq:2-5}
|C_s|^2=\uppi^{-1}|s|\tanh(\uppi|s|)\lesssim S.
\end{equation}
For any two functions in $C_c^\infty(G_n)$ with disjoint supports, the pairing
obtained from \eqref{eq:2-2} agrees with that given by the spectral definition
of $L_n^{\i s}$.
\end{lemma}
\begin{proof}
Let $p_\tau$ be the right convolution kernel of $\e^{-\tau L_n}$ and let
$g_\tau(r)=(4\uppi\tau)^{-1/2}\e^{-r^2/(4\tau)}$ be the heat kernel on $\R$.
Taking the horizontal dimension to be $d=n-1$ in \cite[Proposition~2.1]{ref4},
we have
\begin{align*}
\begin{array}{cl}
    \delta^{-1/2}p_\tau=(2\uppi)^{-d/2}D^{d/2}g_\tau &(d\text{ even}),\smallskip\\
    \displaystyle\delta^{-1/2}p_\tau(r)=\frac1{\sqrt{\uppi}\,(2\uppi)^{d/2}}\int_r^\infty
    \frac{\sinh t}{\sqrt{\cosh t-\cosh r}}D^{(d+1)/2}g_\tau(t)\,\dd t &(d\text{ odd}).
\end{array}
\end{align*}
Here both expressions on the right-hand side are radial functions. Note that the
shift $d^2/4$ in the heat kernel formulas comes from
\eqref{eq:group-hyperbolic-conjugation}.

Substituting the expression for $g_\tau$ into the following integral and making
the change of variables $u=r^2/(4\tau)$, we obtain
\begin{equation}
\label{eq:2-6}
\frac1{\Gamma(-\i s)}\int_0^\infty\tau^{-\i s-1}g_\tau(r)\,\dd\tau=C_s r^{-1-2\i s}.
\end{equation}
We now justify the interchange of differentiation and integration. Fix
$\epsilon>0$. Applying $D$ successively to $g_\tau$, we have, for $w\ge\epsilon$,
\begin{equation}
\label{eq:2-7}
|D^m g_\tau(w)|\le C_{m,\epsilon}\tau^{-1/2}\e^{-mw}\e^{-w^2/(4\tau)}(1+w)^{2m}\sum_{j=1}^m\tau^{-j}.
\end{equation}
Here we have used the fact that the polynomials in $\coth w$ arising from the
differentiation are bounded for $w\ge\epsilon$. Integrating first with respect
to $\tau$, we have
\[
\int_0^\infty \tau^{-3/2-j}\e^{-w^2/(4\tau)}\,\dd\tau=4^{j+1/2}\Gamma(j+1/2)w^{-1-2j}.
\]
Since $\cosh w-\cosh r\sim(w-r)\sinh r$ as $w\to r^+$, the weight in
the Abel integral is of order $(w-r)^{-1/2}$ near $r$. At infinity it
is comparable to $\e^{w/2}$. Thus by \eqref{eq:2-7} and the above
equality, it suffices to integrate $(1+w)^{2m}\e^{-(m-1/2)w}$ for
large $w$. Since $m\ge1$, the double integrals converge absolutely
and locally uniformly for $X\ne Y$.

To differentiate with respect to $r$, let $u=\cosh t-\cosh r$. Then the measure
in the Abel integral becomes $u^{-1/2}\,\dd u$, and for fixed $u$ we have
$\sinh t\,\partial_r t=\sinh r$. Hence applying $D$ in the $r$ variable
amounts to applying $D$ to the function of $t$ under the integral, as in
the proof of Lemma~\ref{res:2-4} below. Replacing $m$ by $m+1$ in
\eqref{eq:2-7} gives the required bound. For differentiation in $\tau$,
the additional factor in the Gaussian estimate is bounded by
$C_m(\tau^{-1}+t^2\tau^{-2})$, and the same calculation applies.

It remains to show that the kernel so obtained agrees with the one given by
the spectral theorem. For this purpose, we use the identity
\[
L_n^{\i s}=\frac1{\Gamma(1-\i s)}\int_0^\infty\tau^{-\i s}L_n\e^{-\tau L_n}\,\dd\tau.
\]
Here the integral converges in the strong operator topology on $L^2(\dd\rho)$.
In fact, since $\int_0^\infty\lambda\e^{-\tau\lambda}\,\dd\tau=1$ for
$\lambda>0$, the multipliers obtained by restricting the integral to finite
subintervals of $(0,\infty)$ are uniformly bounded. Hence the identity follows
by applying the dominated convergence theorem to the spectral integral. For two
smooth functions with compact disjoint supports, integrating by parts in $\tau$
gives the Mellin integral in \eqref{eq:2-6}. Thus in the above expressions
for the heat kernel we need only replace $g_\tau(r)$ by $C_s r^{-\alpha}$.
Here, in passing from the convolution kernel to the integral kernel
by \eqref{eq:group-two-point-kernel}, we have
$\delta(Y)\delta(Y^{-1}X)^{1/2}=b^{-d}(a/b)^{-d/2}=(ab)^{-h}$.
This gives \eqref{eq:2-3} and \eqref{eq:2-4} for odd and even $n$,
respectively. The equality in \eqref{eq:2-5} follows from the reflection
formula for the Gamma function.
\end{proof}

In estimating \eqref{eq:2-4}, we shall take $t=r+v$ for $r\ge1$ and
$t=r\e^v$ for $0<r\le1$. In both cases the singularity occurs at $v=0$,
while $t^{-2\i s}$ becomes $(r+v)^{-2\i s}$ and $r^{-2\i s}\e^{-2\i sv}$,
respectively. We first give the following estimates.

\begin{lemma}[Endpoint oscillation]
\label{res:2-2}
For each $r\ge1$, let $A_r$ be a differentiable function on $(0,\infty)$.
Assume that there exist $C,c>0$, independent of $r$, such that for $v>0$,
\begin{equation}
\label{eq:2-8}
|A_r(v)|\le Cv^{-1/2}\e^{-cv},\qquad |A_r'(v)|\le C(v^{-3/2}+v^{-1/2})\e^{-cv}.
\end{equation}
Then for each integer $j\ge1$ and $r\ge1$, we have
\begin{equation}
\label{eq:2-9}
\left|\int_0^\infty A_r(v)(r+v)^{-1-j-2\i s}\,\dd v\right|
\lesssim_j r^{-1-j}\min\{1,(r/|s|)^{1/2}\}.
\end{equation}
Here we take the minimum to be $1$ when $s=0$. Moreover, for any $A$
satisfying \eqref{eq:2-8}, we have
\begin{equation}
\label{eq:2-10}
\left|\int_0^\infty A(v)\e^{-2\i sv}\,\dd v\right|\lesssim S^{-1/2}.
\end{equation}
\end{lemma}
\begin{proof}
When $|s|\le r$, taking absolute values and applying \eqref{eq:2-8} gives
\eqref{eq:2-9}. Now assume that $|s|>r$ and let $\epsilon=r/|s|$. We divide
the integral into two parts according to whether $0<v<\epsilon$ or
$v\ge\epsilon$. By \eqref{eq:2-8}, the first part is bounded in absolute value
by $Cr^{-1-j}\sqrt\epsilon$. For the second part we integrate by parts, using
$(r+v)^{-2\i s}=\frac{r+v}{-2\i s}\frac{\dd}{\dd v}(r+v)^{-2\i s}$.
The boundary term has the same bound as the first part. Applying
\eqref{eq:2-8} again, we see that the remaining integral is bounded in
absolute value by
\[
Cr^{-1-j}\frac r{|s|}\int_\epsilon^\infty(v^{-3/2}+v^{-1/2}+v^{1/2})\e^{-cv}\,\dd v\lesssim r^{-1-j}\sqrt\epsilon.
\]
Here we have used $r\ge1$ in estimating the derivative of
$(1+v/r)^{-1-j}$. Similarly, to prove \eqref{eq:2-10}, we take absolute
values if $|s|\le1$. If $|s|>1$, we divide the integral at $1/|s|$ and
proceed as above, using the fact that the derivative of the phase is $-2s$.
\end{proof}

We now apply Lemma~\ref{res:2-2} to estimate $f_{n,s}$ and its derivative
when $r\ge1$.

\begin{lemma}[Large-distance radial estimates]
\label{res:2-3}
For $n\ge3$ and $r\ge1$, we have
\begin{equation}
\label{eq:2-11}
|f_{n,s}(r)|\lesssim_n S^{n/2}r^{-2},\qquad
|f'_{n,s}(r)|\lesssim_n S^{n/2+1}r^{-3}.
\end{equation}
For $n=2$ and $r\ge1$, we have the more precise estimates
\begin{gather}
\label{eq:2-12}
|f_{2,s}(r)|\lesssim S^{3/2}r^{-2}\min\{1,\sqrt{r/S}\},\\
\label{eq:2-13}
|f'_{2,s}(r)|\lesssim S^{3/2}r^{-2}(\e^{-2r}+S/r)\min\{1,\sqrt{r/S}\}.
\end{gather}
\end{lemma}
\begin{proof}
Let $F_m(r)=(\sinh r)^mD^m r^{-\alpha}$. By the definition of $D$, we have
\[
F_1=\alpha r^{-\alpha-1},\qquad F_{m+1}=m\coth r\,F_m-F_m'.
\]
Denote $z(z+1)\cdots(z+j-1)$ by $(z)_j$. Using the above relation, we obtain
by induction that
\begin{equation}
\label{eq:2-14}
F_m(r)=\sum_{j=1}^m c_{mj}(r)(\alpha)_j r^{-\alpha-j},\qquad
c_{m+1,j}=m\coth r\,c_{mj}-c_{mj}'+c_{m,j-1}.
\end{equation}
Here $c_{11}=1$ and we take $c_{mj}=0$ for $j<1$ or $j>m$. Note that each
$c_{mj}$ is a polynomial in $\coth r$. Thus, for $r\ge1$, $c_{mj}$ is bounded
and $c_{mj}^{(k)}(r)=O_{m,k}(\e^{-2r})$ for every $k\ge1$.

We first consider the case $n=2m+1$. Substituting \eqref{eq:2-14} into
\eqref{eq:2-3} and using \eqref{eq:2-5} and $|(\alpha)_j|\lesssim_j S^j$, we have
\[
|f_{n,s}(r)|\lesssim S^{1/2}\sum_{j=1}^m S^j r^{-1-j}\lesssim S^{m+1/2}r^{-2}.
\]
Differentiating the expression for $F_m$ in \eqref{eq:2-14} and using
$\e^{-2r}\lesssim r^{-1}$, we obtain the estimate for $f'_{n,s}$ in
\eqref{eq:2-11}.

Now let $n=2m$. Since $D^m t^{-\alpha}=(\sinh t)^{-m}F_m(t)$, making the
change of variables $t=r+v$ in \eqref{eq:2-4} and multiplying both sides
by $(\sinh r)^{m-1/2}$, we see that the weight of $F_m(r+v)$ in the
integral is given by
\[
W_m(r,v)=\frac{(\sinh r)^{m-1/2}(\sinh(r+v))^{1-m}}{\sqrt{\cosh(r+v)-\cosh r}}=B(r,v)^{1-m}E(r,v)^{-1/2},
\]
where
\[
\kappa=\coth r,\quad B(r,v)=\cosh v+\kappa\sinh v,\quad E(r,v)=\sinh v+\kappa(\cosh v-1).
\]
For $0<v\le1$, we have $B\asymp1$ and $E\asymp v$, while for $v\ge1$,
we have $B,E\asymp\e^v$. The constants are independent of $r\ge1$.
Thus $W_m(r,\cdot)$ satisfies \eqref{eq:2-8}. Note that $W_m$ depends on $r$
only through $\kappa$. Since $\kappa'=-\operatorname{csch}^2 r$,
$\sinh v/B\lesssim1$ and $(\cosh v-1)/E\lesssim1$, the estimates in
\eqref{eq:2-8} also hold for $\partial_r W_m$ and its derivative with respect
to $v$, with an additional factor $\e^{-2r}$. By the estimates for $c_{mj}$
and its derivatives, the same conclusions hold with $W_m(r,v)$ replaced by
$W_m(r,v)c_{mj}(r+v)$.

Substituting \eqref{eq:2-14} into the resulting integral and applying
Lemma~\ref{res:2-2} to each term, we obtain
\begin{equation}
\label{eq:2-15}
|f_{2m,s}(r)|\lesssim_m S^{1/2}\sum_{j=1}^m S^j r^{-1-j}\min\{1,\sqrt{r/S}\}.
\end{equation}
Here we have replaced $|s|$ by $S$ in the minimum, which only changes the
constant. Taking $m=1$ in \eqref{eq:2-15} gives \eqref{eq:2-12}.
For $m\ge2$, we consider the following two cases. If $r\ge S$, the right-hand
side of \eqref{eq:2-15} is bounded by $CS^{3/2}r^{-2}\le CS^m r^{-2}$.
If $1\le r\le S$, the $j$th term is $S^jr^{-j-1/2}$. For $2\le j\le m$,
this term is at most $S^m r^{-2}$. For $j=1$, we obtain the same bound by
using $r^{1/2}\le S^{1/2}\le S^{m-1}$. This proves the first inequality in
\eqref{eq:2-11} for even $n\ge4$.

To estimate $f'_{2m,s}$, we first differentiate the integral with respect to
$r$ and then apply Lemma~\ref{res:2-2}. When the derivative falls on $W_m$
or $c_{mj}$, we have an additional factor $O(\e^{-2r})$. When it falls on
$(r+v)^{-\alpha-j}$, we replace $j$ by $j+1$ in \eqref{eq:2-9} and multiply
by $|\alpha+j|\lesssim_m S$. In the latter case the power $r^{-1-j}$
in \eqref{eq:2-15} is replaced by $r^{-2-j}$, while the minimum remains
unchanged. Thus for $|f'_{2m,s}(r)|$ we need only multiply the right-hand
side of \eqref{eq:2-15} by $C(\e^{-2r}+S/r)$. Taking $m=1$ gives
\eqref{eq:2-13}. For $m\ge2$, using $\e^{-2r}\lesssim S/r$ and the two
cases considered above, we obtain the second inequality in \eqref{eq:2-11}.
\end{proof}

For $0<r\le1$, we estimate $\Phi_{n,s}$ directly. For fixed $s\ne0$,
we also determine the coefficient of $r^{-n-2\i s}$ in its expansion
at the origin.

\begin{lemma}[Local radial estimates]
\label{res:2-4}
Let $n\ge2$. If $0<r\le1$, then
\begin{equation}
\label{eq:2-16}
|\Phi_{n,s}(r)|\lesssim_n S^{n/2}r^{-n},\qquad
|\Phi'_{n,s}(r)|\lesssim_n S^{n/2+1}r^{-n-1}.
\end{equation}
Moreover, for each fixed $s\ne0$, as $r\to0^+$ we have
\begin{equation}
\label{eq:2-17}
\Phi_{n,s}(r)=c_{n,s}r^{-n-2\i s}(1+o_s(1)),\qquad
c_{n,s}=4^{\i s}\uppi^{-n/2}\frac{\Gamma(n/2+\i s)}{\Gamma(-\i s)}.
\end{equation}
\end{lemma}
\begin{proof}
Let $\tau=t^2$ and $H(\tau)=t/\sinh t$. Then $D=-2H(\tau)\partial_\tau$.
Note that $H$ is smooth in $\tau$ for $0\le t\le2$. Applying $D$ successively
to $t^{-\alpha}$, we obtain
\begin{equation}
\label{eq:2-18}
D^mt^{-\alpha}=\sum_{j=1}^m b_{mj}(t^2)(\alpha/2)_jt^{-\alpha-2j},\qquad b_{mm}(0)=2^m.
\end{equation}
In fact, $b_{11}=2H$ and $b_{m+1,j}=-2Hb_{mj}'+2Hb_{m,j-1}$, so all the
coefficients are smooth on $[0,4]$. For $n=2m+1$, substituting
\eqref{eq:2-18} into \eqref{eq:2-3} gives \eqref{eq:2-16}. Taking the term
corresponding to $j=m$ and using $b_{mm}(0)=2^m$, we obtain \eqref{eq:2-17}.

Now consider the case $n=2m$. Let $b$ be a smooth function supported in
$[0,2)$ with a fixed finite number of uniformly bounded derivatives.
We first prove that
\begin{equation}
\label{eq:2-19}
\left|\int_r^\infty\frac{\sinh t}{\sqrt{\cosh t-\cosh r}}b(t)t^{-1-2j-2\i s}\,\dd t\right|
\lesssim_j S^{-1/2}r^{-2j},\qquad j\ge1.
\end{equation}
For this purpose, make the change of variables $t=r\e^v$ and write
\[
J(t,r)=\frac{2(\cosh t-\cosh r)}{t^2-r^2}.
\]
Then the integral in \eqref{eq:2-19} becomes
$r^{-2j-2\i s}\int_0^\infty A_r(v)\e^{-2\i sv}\,\dd v$, where
\[
A_r(v)=\sqrt2 b(r\e^v)\frac{\sinh(r\e^v)}{r\e^v}J(r\e^v,r)^{-1/2}\e^{-2jv}(1-\e^{-2v})^{-1/2}.
\]
Note that $J$ extends smoothly across $t=r$. On $0\le r\le t\le2$, it is
bounded above and below by positive constants and its derivatives are bounded.
Since $\partial_v=t\partial_t$, we see that $A_r$ satisfies \eqref{eq:2-8}
uniformly for $0<r\le1$. Applying \eqref{eq:2-10}, we obtain \eqref{eq:2-19}.

We now take a smooth cutoff function supported in $[0,2)$ and equal to $1$
on $[0,3/2]$. We divide the integral in \eqref{eq:2-4} into two parts
using this cutoff and its complement. Substituting \eqref{eq:2-18} into the
first part and applying \eqref{eq:2-19}, we see that its contribution to
$|\Phi_{2m,s}(r)|$ is bounded by
\[
CS^{1/2}\sum_{j=1}^m S^j S^{-1/2}r^{-2j}\lesssim S^mr^{-2m}.
\]
For the second part, since $t\ge3/2$ and $r\le1$, the denominator in
\eqref{eq:2-4} is bounded away from zero. By \eqref{eq:2-14}, the integrand
is a sum of products of $t^{-2\i s}$ and smooth functions decaying exponentially
at infinity. For $|s|>1$, integrating by parts once and using the fact that
the derivative of the phase is $-2s/t$, we obtain a bound of order
$O(S^{m-1/2})$. When $|s|\le1$, $S$ is bounded and we can integrate
the absolute value directly. Adding the two parts gives the first
estimate in \eqref{eq:2-16}.

To estimate $\Phi'_{2m,s}$, write the Abel integral in the form
\[
\mathcal A g(r)=\int_r^\infty\frac{\sinh t}{\sqrt{\cosh t-\cosh r}}g(t)\,\dd t
=\int_0^\infty w^{-1/2}g(\arcosh(\cosh r+w))\,\dd w.
\]
Here the last equality follows by letting $w=\cosh t-\cosh r$. Since
$w$ is now independent of $r$, differentiation of the last expression
gives $D\mathcal A g=\mathcal A Dg$. Indeed, for $g(t)=D^m t^{-\alpha}$
and fixed $r>0$, both $g$ and $Dg$ are bounded near $t=r$ and decay
exponentially at infinity, so we can differentiate under the integral
sign. Taking this $g$ in \eqref{eq:2-4}, we have
$D\Phi_{2m,s}=2\uppi\Phi_{2m+2,s}$. Applying the first estimate with
$m+1$ in place of $m$, we obtain
\[
|\Phi'_{2m,s}(r)|\lesssim \sinh r\,S^{m+1}r^{-2m-2}\lesssim S^{m+1}r^{-2m-1}.
\]
Now fix $s\ne0$ and multiply \eqref{eq:2-4} by $r^{2m+2\i s}$.
In the first part of the integral, take the term with $j=m$ in
\eqref{eq:2-18}. Letting $t=rz$, we see that the resulting integrand
is bounded in absolute value by $C_{m,s}z^{-2m}/\sqrt{z^2-1}$ for $z>1$.
Here we used $\sinh t\lesssim t$ and $\cosh t-\cosh r\gtrsim t^2-r^2$
on the support of the cutoff. Since this bound is integrable on
$(1,\infty)$, we can let $r\to0^+$ under the integral sign by the
dominated convergence theorem. Using $b_{mm}(0)=2^m$ and the equality
\[
\sqrt2\int_1^\infty\frac{z^{-2m-2\i s}}{\sqrt{z^2-1}}\,\dd z
=\sqrt{\uppi/2}\,\frac{\Gamma(m+\i s)}{\Gamma(m+1/2+\i s)}
\]
we get precisely the constant $c_{n,s}$ in \eqref{eq:2-17}. The last
equality follows by taking $u=z^{-2}$ and using the beta integral.
For $j<m$ the same change of variables $t=rz$ gives an additional factor
$r^{2(m-j)}$. These terms tend to zero, as does the contribution of the
complementary cutoff, since the latter integral is bounded for fixed $s$
before multiplication by $r^{2m+2\i s}$.
\end{proof}

As a direct consequence of Lemma~\ref{res:2-4}, we have the following estimate
for the derivatives of the kernel with respect to the source variable.
\begin{corollary}
\label{res:2-5}
Let $Y=o$ and $0<r=r(X,o)\le1$. Then
\begin{equation}
\label{eq:2-20}
|\nabla_yK_{n,s}(X,o)|+|\mathcal V_b K_{n,s}(X,o)|\lesssim_n S^{n/2+1}r^{-n-1}.
\end{equation}
\end{corollary}
\begin{proof}
Since $r\le1$, we have $a\asymp1$. Note that the derivative of the distance
in each direction of the orthonormal frame at $o$ is bounded in absolute
value by $1$. Differentiating \eqref{eq:2-2} with respect to the source
variable and applying Lemma~\ref{res:2-4}, we obtain \eqref{eq:2-20}.
\end{proof}

\subsection{Admissible rectangles and a subdivision criterion}
\begin{definition}
\label{res:3-1}
We call $R=Q\times[a_0\e^{-r},a_0\e^r)$ an \emph{admissible} rectangle if $Q$ is
a dyadic cube in $\R^d$ and its side length $\ell$ satisfies
\begin{equation}
\label{eq:3-1}
\begin{cases}
a_0\e^2r\le\ell<a_0\e^8r,&0<r<1,\\
a_0\e^{2r}\le\ell<a_0\e^{8r},&r\ge1.
\end{cases}
\end{equation}
Here $r=r_R$ denotes the logarithmic half-height of $R$. To divide $R$ vertically
into $N$ parts of equal Haar measure, we take $a_0\e^{-r+2jr/N}$, $j=0,\dots,N$,
as the endpoints of the intervals. Throughout this paper, $D_0Q$ denotes the
cube with the same center as $Q$ and side length $D_0\ell$.
\end{definition}

We first recall the following properties of the dyadic grid of admissible
rectangles.
\begin{lemma}[Admissible dyadic grid]
\label{res:3-2}
There exists a sequence $\{\mathcal D_j\}_{j\in\mathbb Z}$ of partitions of $G_n$
into admissible rectangles. For any two rectangles belonging to different
levels, either one contains the other or they are disjoint. For each
$R\in\mathcal D_j$, there exists a unique parent $R'\in\mathcal D_{j+1}$ such
that, with $C_d=\max(2^d,3)$,
\begin{equation}
\label{eq:3-2}
R\subset R',\qquad \rho(R')\le C_d\rho(R).
\end{equation}
For every child of $R'$, its measure is at most $2\rho(R')/3$. The measures
of the successive ancestors of $R$ tend to infinity and those of any sequence
of successive descendants tend to zero. The differentiation theorem holds
for locally integrable functions with respect to this grid. Moreover, we have
\begin{equation}
\label{eq:3-3}
r_R\le r_{R'}\le C_dr_R.
\end{equation}
\end{lemma}
\begin{proof}
For the construction of the grid, we refer to \cite[Theorem~3.1]{ref2}.
By \cite[Lemma~2.2(i)--(iv)]{ref3}, we have the required partitions and
the inclusion property. In particular, parts~(iii) and~(iv) give
\eqref{eq:3-2} and the upper bound $2\rho(R')/3$ for the measure of a child,
respectively. Note that by \eqref{eq:3-2}, we also have
$\rho(R)\ge C_d^{-1}\rho(R')$, where we take $C_1=3$ when $d=1$.

Iterating the estimate for a child $k$ times, we see that the $k$th
ancestor of $R$ has measure at least $(3/2)^k\rho(R)$ and each $k$th
generation descendant has measure at most $(2/3)^k\rho(R)$. To prove
the differentiation theorem, fix $(x,a)\in G_n$ and let $R$ run through
the successive descendants containing $(x,a)$. We claim that $r_R\to0$.
In fact, since $a\e^{-r_R}\le a_0\le a\e^{r_R}$, by \eqref{eq:3-1}
we have $\ell_R\ge a\e^{r_R}$ for $r_R\ge1$ and $\ell_R\ge a\e r_R$
for $r_R<1$. Thus our claim follows from $\rho(R)=2r_R\ell_R^d\to0$.
Consequently $a_0\to a$ and both $\ell_R$ and $2a_0\sinh r_R$ are
comparable to $ar_R$ for $r_R$ sufficiently small. Since these rectangles
shrink to $(x,a)$ with bounded eccentricity and the density of $\rho$
is smooth and positive there, we can apply the Lebesgue differentiation
theorem.

Finally, $R\subset R'$ implies $r_R\le r_{R'}$ and $\ell_R\le\ell_{R'}$.
Using \eqref{eq:3-2}, we have
$r_{R'}/r_R=(\rho(R')/\rho(R))(\ell_R/\ell_{R'})^d\le C_d$,
which proves \eqref{eq:3-3}.
\end{proof}

We next give a sufficient condition for $T$ to be of weak type $(1,1)$.
In the following decomposition, we first select a rectangle $R$ and
then take the average of $f$ on each of its subrectangles. For $n\ge3$,
the number of subrectangles is independent of $R$. In dimension two,
both this number and the ratio $\rho(E_R)/\rho(R)$ depend on $R$, where
$E_R$ is an enlargement of $R$. For this reason, we allow the level at
which we select a rectangle to depend on its enlargement.
\begin{lemma}[Subdivision criterion with a variable threshold]
\label{res:3-3}
Let $T$ be a linear operator on $L^2(\dd\rho)$ with $\|T\|_{2\to2}\le1$.
Suppose that the kernel $K$ of $T$ is smooth away from the diagonal.
Given $B\ge1$, assume that for each $R$ in the grid there exist a number
$V_R\ge1$, a measurable set $E_R$ containing a neighborhood of $R$ and
a partition of $R$ into $M_R$ coordinate subrectangles of equal measure
satisfying the following conditions.
\begin{enumerate}
\item If $r_R<1$, then $V_R=1$. For the parent $R'$ of any $R$, we have $V_{R'}\le CV_R$.
\item We have $\rho(E_R)\le CV_R\rho(R)$ and $M_RV_R\le CB^2$.
\item For $Y$ and $Z$ belonging to the same subrectangle of $R$,
\begin{equation}
\label{eq:3-4}
\int_{E_R^c}|K(X,Y)-K(X,Z)|\,\dd\rho(X)\le CB.
\end{equation}
\end{enumerate}
Here $C$ is independent of $B$ and $R$. Under these assumptions, we have
\begin{equation}
\label{eq:3-5}
\|T\|_{L^1(\dd\rho)\to L^{1,\infty}(\dd\rho)}\lesssim B.
\end{equation}
\end{lemma}
\begin{proof}
Given $f\in L^1\cap L^2$ and $\lambda>0$, let $R_i$ be the maximal
rectangles in the grid for which
\begin{equation}
\label{eq:3-6}
\frac1{\rho(R_i)}\int_{R_i}|f|\,\dd\rho>\frac{\lambda V_{R_i}}B.
\end{equation}
To see that we can make such a choice, fix a rectangle satisfying
\eqref{eq:3-6}. Since $f\in L^1$, the averages of $|f|$ over its successive
ancestors tend to zero, whereas the right-hand side of \eqref{eq:3-6}
is always at least $\lambda/B$. Hence only finitely many of these
ancestors satisfy \eqref{eq:3-6}. By the inclusion property, the $R_i$
are pairwise disjoint.

Denote the parent of $R_i$ by $R_i'$. By maximality, the average of $|f|$
over $R_i'$ is at most $\lambda V_{R_i'}/B$. Using \eqref{eq:3-2} and
condition~(1), we obtain
\begin{equation}
\label{eq:3-7}
\frac{\lambda V_{R_i}}B<\frac1{\rho(R_i)}\int_{R_i}|f|\,\dd\rho\le C\frac{\lambda V_{R_i}}B.
\end{equation}
Here we do not need any monotonicity of $V_R$ along a chain of rectangles.
Since $V_R=1$ for $r_R<1$, by the differentiation theorem we have
$|f|\le\lambda/B$ almost everywhere outside $\bigcup_i R_i$.

For each subrectangle $C$ of $R_i$, let $f_C=\rho(C)^{-1}\int_C f\,\dd\rho$.
Define $G$ to be $f_C$ on $C$ and $f$ outside $\bigcup_i R_i$. Since the
subrectangles of $R_i$ have the same measure, we have
$|f_C|\le M_{R_i}\rho(R_i)^{-1}\int_{R_i}|f|\,\dd\rho$.
Combining \eqref{eq:3-7} with the estimate for $|f|$ outside $\bigcup_i R_i$
and taking the supremum over $\mathcal D=\bigcup_j\mathcal D_j$, we obtain
\begin{equation}
\label{eq:3-8}
\|G\|_1\le\|f\|_1,\qquad
\|G\|_\infty\lesssim\frac{\lambda}{B}\sup_{R\in\mathcal D}M_RV_R\lesssim\lambda B,\qquad
\|G\|_2^2\lesssim\lambda B\|f\|_1.
\end{equation}
Let $h_C=(f-f_C)\mathbf1_C$. Then $\int h_C\,\dd\rho=0$ for every $C$.
By the disjointness of the subrectangles, we have
\begin{equation}
\label{eq:3-9}
\sum_C\|h_C\|_1\le2\|f\|_1,\qquad
\sum_C\|h_C\|_2^2\le\|f\|_2^2.
\end{equation}
Consequently, the decomposition $f=G+\sum_Ch_C$ holds in both $L^1$ and $L^2$.

Now let $E=\bigcup_i E_{R_i}$. By condition~(2) and \eqref{eq:3-6},
\begin{equation}
\label{eq:3-10}
\lambda\rho(E)\lesssim\lambda\sum_i V_{R_i}\rho(R_i)
\le B\sum_i\int_{R_i}|f|\,\dd\rho\le B\|f\|_1.
\end{equation}
For $C\subset R_i$, fix $Z_C\in C$. Since the integral of $h_C$ is zero, we have
\[
Th_C(X)=\int_C[K(X,Y)-K(X,Z_C)]h_C(Y)\,\dd\rho(Y),\quad\text{for a.e. }X\notin E_{R_i}.
\]
To see this, we first approximate $h_C$ in $L^1\cap L^2$ by smooth functions
supported in the interior of $C$. On each compact subset of $(\overline C)^c$,
the corresponding kernel integrals converge uniformly. On the other hand,
by the $L^2$ boundedness of $T$, the images of the approximating functions
converge to $Th_C$ in $L^2$. Taking an exhaustion of $(\overline C)^c$ by
compact subsets and noting that $\rho(\partial C)=0$, we get the above
identity. Applying Tonelli's theorem and then \eqref{eq:3-4}, we obtain
\[
\int_{E_{R_i}^c}|Th_C|\,\dd\rho\lesssim B\|h_C\|_1.
\]
Summing over $C$ and using \eqref{eq:3-9}, we see that the series of kernel
integrals converges absolutely in $L^1(E^c)$. Also, by \eqref{eq:3-9} and
the $L^2$ boundedness of $T$, the partial sums of $\sum_C Th_C$ converge
to $T\sum_C h_C$ in $L^2$. Taking subsequences converging almost everywhere
on sets of finite measure, we see that the two limits agree on $E^c$.
Thus,
\begin{equation}
\label{eq:3-11}
\int_{E^c}\left|T\sum_C h_C\right|\,\dd\rho\lesssim B\|f\|_1.
\end{equation}
Applying Chebyshev's inequality to $TG$ and to $T\sum_C h_C$ on $E^c$,
and combining \eqref{eq:3-8}, \eqref{eq:3-10} and \eqref{eq:3-11}, we obtain
$\lambda\rho\{|Tf|>\lambda\}\lesssim B\|f\|_1$. Now for any $f\in L^1$,
take a sequence in $L^1\cap L^2$ converging to $f$ in $L^1$. Applying the
above inequality to the differences of the approximating functions and
using completeness for convergence in measure, we obtain a unique extension
of $T$ to $L^1$ satisfying the same estimate. This completes the proof.
\end{proof}

\section[Proof of Theorem 1.1: Upper estimate]{Proof of Theorem~\ref{res:1-1}: Upper estimate}
\label{sec:upper}
\subsection{Dimensions at least three}
We first consider the case $n\ge3$. Let $q=d/2\ge1$. In order to apply
Lemma~\ref{res:3-3}, we consider a kernel of the form
\begin{equation}
\label{eq:4-1}
K(X,Y)=A(X,Y)F(w),\qquad A(X,Y)=(ab\sinh w)^{-q},\quad w=r(X,Y),
\end{equation}
where for some $B\ge1$ we have
\begin{align}
\label{eq:4-2}
|F(w)|\le Bw^{-2},\qquad |F'(w)|\le BSw^{-3} \qquad &(w\ge1),\\
\label{eq:4-3}
(|\nabla_yK|+|\mathcal V_b K|)|_{Y=o}\le BSw^{-n-1} \qquad &(0<w\le1).
\end{align}
By Lemma~\ref{res:2-3} and Corollary~\ref{res:2-5}, the kernel of
$L_n^{\i s}$ satisfies the above estimates with $B=C_nS^{n/2}$.

Recall from Section~\ref{sec:basic-analysis} that applying the same left
translation to all the variables leaves the integral of the absolute
kernel difference unchanged. The same holds for the integrals of the
absolute values of the derivatives with respect to $Y=(y,b)$, provided we
multiply the horizontal derivatives by $b$.
\begin{lemma}[Angular integration]
\label{res:4-1}
Let $Y=o$. Using polar coordinates in the $x$ variable and integrating
over the angular variables, we have
\begin{equation}
\label{eq:4-4}
\begin{gathered}
A(X,o)\,\dd\rho(X)=\omega_{d-1}W_q(w,a)\frac{\dd a}{a}\,\dd w,\\
W_q(w,a)=\left[\frac{2\cosh w-a-a^{-1}}{\sinh w}\right]^{q-1},\qquad \e^{-w}\le a\le\e^w,
\end{gathered}
\end{equation}
where $\omega_{d-1}$ denotes the surface area of the unit sphere in $\R^d$.
For $w\ge1$, we have
\begin{equation}
\label{eq:4-5}
\int_{\e^{-w}}^{\e^w} W_q\,\frac{\dd a}{a}\lesssim_n w,\qquad
\int_{\e^{-w}}^{\e^w} W_q\frac{|\mathcal V_b A|}A\,\frac{\dd a}{a}\lesssim_n1,\qquad
\int_{\e^{-w}}^{\e^w} W_q|\nabla_yw|\,\frac{\dd a}{a}\lesssim_n1.
\end{equation}
Moreover, we have $|\mathcal V_b w|\le1$ and $|\nabla_yA|/A=q\coth w\,|\nabla_yw|$.
\end{lemma}
\begin{proof}
Let $t=|x|$. By the formula for the hyperbolic distance, we have
$t^2=2a\cosh w-a^2-1$ and $t\,\dd t=a\sinh w\,\dd w$. Making this change
of variables in the polar coordinate formula, we obtain \eqref{eq:4-4}.
Note that for $q\ge1$ and $w\ge1$, $0\le W_q\le(2\coth w)^{q-1}\lesssim_n1$,
which gives the first inequality in \eqref{eq:4-5}. Differentiating with
respect to $Y$ and then taking $Y=o$, we obtain
\begin{equation}
\label{eq:4-6}
\mathcal V_b w=\frac{a^{-1}-\cosh w}{\sinh w},\qquad
\frac{|\mathcal V_b A|}A=q\frac{|a^{-1}\cosh w-1|}{\sinh^2 w},\qquad
|\nabla_yw|=\frac t{a\sinh w}.
\end{equation}
Since $\e^{-w}\le a\le\e^w$, we have $|\mathcal V_b w|\le1$. By
\eqref{eq:4-6}, the second integral in \eqref{eq:4-5} is bounded by
\[
C_n\frac{\cosh w\int_{\e^{-w}}^{\e^w} a^{-1}\frac{\dd a}{a}+2w}{\sinh^2 w}\lesssim_n1.
\]
Similarly, using $t^2\le2a\cosh w$, we can bound the last integral in
\eqref{eq:4-5} by
\[
C_n\frac{\sqrt{2\cosh w}}{\sinh w}\int_{\e^{-w}}^{\e^w} a^{-1/2}\frac{\dd a}{a}\lesssim_n1.
\]
Finally, differentiating $A$ in \eqref{eq:4-1} with respect to $y$, we
obtain the desired identity for $|\nabla_yA|/A$.
\end{proof}

We next estimate the integrals of the derivatives of $K$ with respect to
$Y$. For large rectangles we will also need estimates in terms of the
horizontal distance $|x-y|$.
\begin{lemma}[Integrated source gradients]
\label{res:4-2}
Let $Y=(y,b)$. For any $0<\eta\le1$, we have
\begin{equation}
\label{eq:4-7}
\int_{r(X,Y)\ge\eta}(b|\nabla_yK(X,Y)|+|\mathcal V_b K(X,Y)|)\,\dd\rho(X)\lesssim_n BS/\eta.
\end{equation}
Moreover, for $R_0\ge4b$, letting $k_0=\log(R_0/b)$, we have
\begin{align}
\label{eq:4-8}
\int_{|x-y|\ge R_0}|\nabla_yK|\,\dd\rho&\lesssim_n\frac B{R_0}(k_0^{-1}+Sk_0^{-2}),\\
\label{eq:4-9}
\int_{|x-y|\ge R_0}|\mathcal V_b K|\,\dd\rho&\lesssim_n B\left(\frac{b^2}{R_0^2k_0}+\frac S{k_0}\right).
\end{align}
\end{lemma}
\begin{proof}
To prove \eqref{eq:4-7}, by a left translation we may assume that $Y=o$.
For $\eta\le w\le1$, applying \eqref{eq:4-3} and integrating in $w$,
we see that this part of the integral is bounded by
$C_nBS\int_\eta^1 w^{-2}\,\dd w\lesssim_n BS/\eta$.
Now consider $w\ge1$. Differentiating the product in \eqref{eq:4-1}
and applying Lemma~\ref{res:4-1}, we can bound the integrals of the
terms involving derivatives of $A$, the term involving $F'\nabla_yw$
and the term involving $F'\mathcal V_b w$, respectively, by
\[
C_nB\int_1^\infty w^{-2}\,\dd w,\qquad
C_nBS\int_1^\infty w^{-3}\,\dd w,\qquad
C_nBS\int_1^\infty w^{-2}\,\dd w .
\]
Combining the estimates for the two parts gives \eqref{eq:4-7}.

We now prove \eqref{eq:4-8} and \eqref{eq:4-9}. Write $t=|x-y|$,
$D_1=t^2+a^2$ and define
\begin{equation}
\label{eq:4-10}
P=\sqrt{(t^2+(a-b)^2)(t^2+(a+b)^2)}.
\end{equation}
Note that $ab\sinh w=P/2$, so that $A=(2/P)^q$. Since $t\ge4b$,
we have $P\asymp D_1$. Differentiating both sides of
$P^2=(D_1+b^2)^2-4a^2b^2$, we obtain
\begin{equation}
\label{eq:4-11}
A\lesssim_n D_1^{-q},\qquad |\nabla_yA|\lesssim_n A/t,\qquad
|\mathcal V_b A|\lesssim_n Ab^2/D_1.
\end{equation}
On the other hand, we have $|\nabla_yw|=2t/P\lesssim t^{-1}$ and
$|\mathcal V_b w|\le1$. Combining these estimates with \eqref{eq:4-2}, we get
\begin{align*}
|\nabla_yK|&\lesssim_n BAt^{-1}(w^{-2}+Sw^{-3}),\\
|\mathcal V_b K|&\lesssim_n BA((b^2/D_1)w^{-2}+Sw^{-3}).
\end{align*}
Here we keep the factor $b^2/D_1$ obtained by differentiating $A$ with
respect to $\log b$, since we will use this cancellation in the integration
with respect to $t$.

Let $k=\log(t/b)$. Making the change of variables $a=t\e^z$ and integrating
in the angular variables, we obtain
\begin{equation}
\label{eq:4-12}
\cosh w=\frac tb\cosh z+\frac b{2t}\e^{-z},\qquad w\asymp k+|z|,\qquad
A\,\dd\rho\lesssim_n\frac{\dd t}{t}\frac{\dd z}{(1+\e^{2z})^q},
\end{equation}
where we have used polar coordinates in $x-y$. For $p>1$, we have
\[
\int_{\R}\frac{(k+|z|)^{-p}}{(1+\e^{2z})^q}\,\dd z\le\frac2{p-1}k^{1-p}.
\]
Thus, integrating first in $z$ and then in $t$, we see that the left-hand
side of \eqref{eq:4-8} is bounded by
\[
C_nB\int_{R_0}^\infty\frac{k^{-1}+Sk^{-2}}{t^2}\,\dd t
\le\frac{C_nB}{R_0}(k_0^{-1}+Sk_0^{-2}).
\]
To prove \eqref{eq:4-9}, we first integrate the term containing
$\mathcal V_b A$. Its integral is bounded by
$C_nB\int_{R_0}^\infty b^2t^{-3}k^{-1}\,\dd t\le C_nBb^2/(R_0^2k_0)$.
For the term containing $F'$, we integrate in $z$ as above and then
make the change of variables $k=\log(t/b)$. The resulting bound is
$C_nBS\int_{R_0}^\infty t^{-1}[\log(t/b)]^{-2}\,\dd t=C_nBS/k_0$.
This completes the proof.
\end{proof}

Applying the estimates above, we now verify the condition on the kernel
difference in Lemma~\ref{res:3-3}.
\begin{lemma}[Fixed enlargement and equal subdivisions]
\label{res:4-3}
Let $R=Q\times[a_0\e^{-r},a_0\e^r)$ be an admissible rectangle. Fix a
sufficiently large constant $D_0=D_0(n)$ and define
\begin{equation}
\label{eq:4-13}
E_R=D_0Q\times[a_0\e^{-D_0r},a_0\e^{D_0r}].
\end{equation}
For an integer $N\ge S$, divide each horizontal coordinate interval into
$N$ intervals of equal length and the vertical interval into $N$ intervals
of equal Haar measure. Then for any $Y,Z$ belonging to the same subrectangle,
we have
\begin{equation}
\label{eq:4-14}
\int_{E_R^c}|K(X,Y)-K(X,Z)|\,\dd\rho(X)\lesssim_n B.
\end{equation}
\end{lemma}
\begin{proof}
By applying a left translation, we may assume that the center of $R$ is
$o$, so that $a_0=1$. Indeed, the factors arising from the kernel and the
measure cancel each other. Although the translated cube need not be dyadic,
we only use the estimates for its side length in \eqref{eq:3-1}.
Let $Y=(y,b)$ and $Z=(z,c)$ belong to the same subrectangle and put
$\gamma(\theta)=((1-\theta)y+\theta z,b^{1-\theta}c^\theta)$,
$0\le\theta\le1$. Then $\gamma$ lies in this subrectangle. The horizontal
coordinate and the logarithm of the vertical coordinate vary at constant
speeds satisfying
\begin{equation}
\label{eq:4-15}
|y-z|\le\sqrt d\,\ell/N,\qquad |\log(b/c)|\le2r/N.
\end{equation}
First consider the case $r<1$. Along $\gamma$ the vertical coordinate is
comparable to $1$, and by \eqref{eq:3-1}, $\ell\le\e^8r$. We claim that
for some fixed small constant $c_0>0$, the ball of radius $c_0r$ centered at
any point of $R$ is contained in $E_R$. In fact, by the formula for a ball
in Section~\ref{sec:basic-analysis}, the ratio of the vertical coordinate
to that of the center lies in $[\e^{-c_0r},\e^{c_0r}]$. For a center $(y,b)$
the horizontal displacement is at most $b\sinh(c_0r)\lesssim c_0r$, while the
distance from $Q$ to the boundary of $D_0Q$ is at least a constant times
$\ell\ge\e^2r$. This proves the claim. Integrating the derivatives of
$K$ along $\gamma$ and applying \eqref{eq:4-7} with $\eta=c_0r$, we can bound
the left-hand side of \eqref{eq:4-14} by $C_n(r/N)(BS/r)\le C_nB$.

Now assume $r\ge1$. Then $\e^{2r}\le\ell<\e^{8r}$. We first consider
$x\notin D_0Q$. For any $(y,b)$ on $\gamma$, we have
$|x-y|\ge R_0=(D_0-1)\ell/2$. Since $\e^{-r}\le b\le\e^r$, taking $D_0$
sufficiently large, we get $R_0\ge4b$ and $\log(R_0/b)\ge r$. By
\eqref{eq:4-8} and \eqref{eq:4-9}, the integrals of $|\nabla_yK|$ and
$|\mathcal V_b K|$ are bounded respectively by
\[
\frac{C_nB}{\ell}(r^{-1}+Sr^{-2}),\qquad C_nB(\e^{-2r}/r+S/r).
\]
Multiplying these estimates by the corresponding bounds in \eqref{eq:4-15}
and integrating in $\theta$, we obtain the upper bound $C_nBS/N\le C_nB$.

It remains to estimate the integral over the set where $x\in D_0Q$ and
$a\notin[\e^{-D_0r},\e^{D_0r}]$. Fix $Y=(y,b)\in R$. For $a<\e^{-D_0r}$,
since $a\le b/2$, we have
\[
A(X,Y)\lesssim_n(|x-y|^2+b^2)^{-d/2},\qquad w\ge\log(1/a)-r.
\]
Integrating first in $x$ and dividing the radial integral at $t=b$, we get
\begin{equation}
\label{eq:4-16}
\int_0^{C_n\ell}\frac{t^{d-1}}{(t^2+b^2)^{d/2}}\,\dd t
\lesssim_n 1+\log_+(\ell/b)\lesssim_n r.
\end{equation}
Thus, by \eqref{eq:4-2} and the change of variables $t=\log(1/a)$, we obtain
\[
\int_{a<\e^{-D_0r},\,x\in D_0Q}|K(X,Y)|\,\dd\rho\lesssim_n B\int_{D_0r}^\infty\frac r{(t-r)^2}\,\dd t\lesssim_n B.
\]
On the other hand, for $a>\e^{D_0r}$ we have $a\ge2b$, $A\lesssim_n a^{-d}$
and $w\ge\log a-r$. Using $\ell^d\le\e^{8dr}$ and taking $D_0>8$, we get
\[
\int_{a>\e^{D_0r},\,x\in D_0Q}|K(X,Y)|\,\dd\rho
\lesssim_n B\ell^d\int_{\e^{D_0r}}^\infty a^{-d}(\log a-r)^{-2}\frac{\dd a}{a}\lesssim_n B.
\]
Replacing $Y$ by $Z$ in the last two integrals, we still have the upper
bound $C_nB$. Thus \eqref{eq:4-14} follows from the triangle inequality
and the estimate for $x\notin D_0Q$.
\end{proof}

We are now in a position to prove the upper estimate for $n\ge3$.
\begin{proposition}
\label{res:4-4}
Let $n\ge3$. Then $\|L_n^{\i s}\|_{1\to1,\infty}\lesssim_n S^{n/2}$.
\end{proposition}
\begin{proof}
As we have seen, \eqref{eq:4-2} and \eqref{eq:4-3} hold for the kernel
of $L_n^{\i s}$ with $B=C_nS^{n/2}$. Taking $N=\lceil S\rceil$ in
Lemma~\ref{res:4-3}, we divide each $R$ into $N^n$ subrectangles. Since
$\rho(E_R)=D_0^n\rho(R)$ and $N^n\lesssim_n B^2$, we can take $V_R=1$
and $M_R=N^n$ in Lemma~\ref{res:3-3}. In this case the right-hand side
of \eqref{eq:3-6} is comparable to $\lambda S^{-n/2}$. Now the estimate
for the kernel difference follows from \eqref{eq:4-14}. This, together
with \eqref{eq:group-imaginary-power-l2}, allows us to apply
Lemma~\ref{res:3-3} to obtain the desired result.
\end{proof}

\subsection{Dimension two}
\label{sec:upper-two}
In this subsection $n=2$ and $x,y\in\R$. For $t\ge1$, let
\begin{equation}
\label{eq:5-1}
U_S(t)=\min(t^{-1/2},\sqrt S\,t^{-1}),\qquad
W_S(t)=\min(t^{-3/2},\sqrt S\,t^{-2}),\qquad
\beta_S(t)=SW_S(t).
\end{equation}
With this notation, \eqref{eq:2-12} reads $|f_{2,s}(t)|\lesssim\beta_S(t)$.
Here $U_S(t)=tW_S(t)$ and $W_S(t)$ is equal to $t^{-3/2}$ for
$1\le t\le S$ and to $\sqrt S\,t^{-2}$ for $t\ge S$. Thus all three
functions in \eqref{eq:5-1} are decreasing. For any fixed $c>0$, we have
$W_S(ct)\asymp_c W_S(t)$ whenever $t,ct\ge1$, uniformly in $S$.
The same holds for $U_S$ and $\beta_S$.

\begin{lemma}[Two-dimensional kernel and integrated gradient]
\label{res:5-1}
We can write the kernel $K_s$ of $L_2^{\i s}$ as
\begin{equation}
\label{eq:5-2}
K_s(X,Y)=A(X,Y)F_s(w),\qquad A(X,Y)=(ab)^{-1/2}\e^{-w/2},\qquad w=r(X,Y),
\end{equation}
where, for $t\ge1$,
\begin{equation}
\label{eq:5-3}
|F_s(t)|\lesssim\beta_S(t),\qquad |F_s'(t)|\lesssim(S/t)\beta_S(t).
\end{equation}
Moreover, for any $Y=(y,b)$ and $0<\eta\le1$, we have
\begin{equation}
\label{eq:5-4}
\int_{r(X,Y)\ge\eta}(b|\partial_yK_s(X,Y)|+|\mathcal V_b K_s(X,Y)|)\,\dd\rho(X)\lesssim S^2/\eta.
\end{equation}
\end{lemma}
\begin{proof}
Comparing \eqref{eq:5-2} with \eqref{eq:2-2}, we have
\[
F_s(t)=\frac{\e^{t/2}}{\sqrt{\sinh t}}f_{2,s}(t)=\sqrt2(1-\e^{-2t})^{-1/2}f_{2,s}(t).
\]
Note that for $t\ge1$ the factor multiplying $f_{2,s}(t)$ is bounded and
its derivative is $O(\e^{-2t})$. Applying \eqref{eq:2-12} and
\eqref{eq:2-13} and using $\e^{-2t}\lesssim S/t$, we obtain \eqref{eq:5-3}.

To prove \eqref{eq:5-4}, we first apply a left translation to both $X$ and $Y$
so that $Y=o$. By Corollary~\ref{res:2-5} and the formula for radial
integration in Section~\ref{sec:basic-analysis}, the integral over
$\eta\le w\le1$ is bounded by $CS^2/\eta$.

Now consider the case $w\ge1$. Letting $z=\log(a\e^w)$, we have
$0\le z\le2w$. Adding the integrals over $x>0$ and $x<0$, we obtain
\begin{equation}
\label{eq:5-5}
A\,\dd\rho=J_w(z)\,\dd z\,\dd w,\qquad
J_w(z)=\frac{1-\e^{-2w}}{\sqrt{(1-\e^{-z})(1-\e^{-(2w-z)})}}.
\end{equation}

Indeed, $x^2=(\e^w-a)(a-\e^{-w})$. Thus, for fixed $a$, the two
values of $x$ together give $\dd x=2a\sinh w\,|x|^{-1}\dd w$ in the integral.
Since the singularities of $J_w$ at both endpoints in \eqref{eq:5-5} are
integrable, we have $\int_0^{2w}J_w\,\dd z\lesssim w$.

Differentiating $w$ and $A$ with respect to the coordinates of $Y$ and then
taking $Y=o$, we have
\begin{align*}
|\mathcal V_b w|&\le 1, &
1+\mathcal V_b w&=\frac{2(\e^{-z}-\e^{-2w})}{1-\e^{-2w}},\\
\mathcal V_b\log A&=-\tfrac12(1+\mathcal V_b w), &
\partial_y\log A&=-w_y/2 .
\end{align*}
By the formula for $x^2$ above, we also have
\[
|w_y|=\frac{2\e^{-z/2}\sqrt{(1-\e^{-z})(1-\e^{-(2w-z)})}}{1-\e^{-2w}}.
\]
Combining this identity with \eqref{eq:5-5}, we have
$J_w|w_y|=2\e^{-z/2}$, whose integral over $[0,2w]$ is at most $4$.
Moreover,
\[
\int_0^{2w}J_w|\mathcal V_b\log A|\,\dd z\lesssim1.
\]
To see this, we divide the interval of integration at $z=w$. On $[0,w]$,
the integrand is bounded by a constant times $\e^{-z}(1-\e^{-z})^{-1/2}$.
On $[w,2w]$, letting $h=2w-z$, we obtain the bound
$C\e^{-2w+h}(1-\e^{-h})^{-1/2}$. Applying \eqref{eq:5-3} and using the above
estimates, we see that the integral of the two derivatives over $w\ge1$
is bounded by
\[
C\int_1^\infty\beta_S(t)\,\dd t+CS\int_1^\infty\beta_S(t)\,\dd t\lesssim S^2,
\]
where in the last inequality we have used
$\int_1^\infty\beta_S(t)\,\dd t\lesssim S$, which follows by splitting
the integral at $t=S$. Returning to the original coordinates, we obtain
the factor $b$ in front of $|\partial_yK_s|$. This proves \eqref{eq:5-4}.
\end{proof}

\begin{lemma}[Far-horizontal estimates in dimension two]
\label{res:5-2}
Let $R_0\ge4b$ and put $k_0=\log(R_0/b)$. Then we have
\begin{align}
\label{eq:5-6}
\int_{|x-y|\ge R_0}|\partial_yK_s|\,\dd\rho&\lesssim\frac S{R_0}(U_S(k_0)+SW_S(k_0)),\\
\label{eq:5-7}
\int_{|x-y|\ge R_0}|\mathcal V_b K_s|\,\dd\rho&\lesssim S\left(\frac{b^2}{R_0^2}U_S(k_0)+SU_S(k_0)\right).
\end{align}
\end{lemma}
\begin{proof}
Let $t=|x-y|$ and $D_1=t^2+a^2$. With $P$ as in \eqref{eq:4-10}, we can
write the function $A$ in \eqref{eq:5-2} as
\[
A=\frac{\sqrt2}{\sqrt{D_1+b^2+P}}.
\]
For $t\ge4b$, by direct differentiation, we have
\[
A\asymp D_1^{-1/2},\quad |A_y|\lesssim A/t,\quad |\mathcal V_b A|\lesssim Ab^2/D_1,\quad
|w_y|\lesssim t^{-1},\quad |\mathcal V_b w|\le1.
\]
Making the change of variables $a=t\e^z$ and writing $k=\log(t/b)$, we
have $w\asymp k+|z|$ and
\[
A\,\dd\rho\lesssim\frac{\dd t}t\frac{\dd z}{\sqrt{1+\e^{2z}}}\le\frac{\dd t}t\,\dd z
\]
up to an absolute constant, where we have taken into account the two values
$x=y\pm t$. Integrating the functions in \eqref{eq:5-1} separately on the
two sides of $S$, we obtain
\begin{equation}
\label{eq:5-8}
\begin{aligned}
\int_{\R}\beta_S(k+|z|)\,\dd z&\lesssim SU_S(k),&
\int_{\R}\frac{\beta_S(k+|z|)}{k+|z|}\,\dd z&\lesssim SW_S(k),\\
\int_k^\infty W_S(t)\,\dd t&\lesssim U_S(k).
\end{aligned}
\end{equation}
Applying these estimates to the two terms obtained by differentiating
$A F_s(w)$ with respect to $y$, we see that the left-hand side of
\eqref{eq:5-6} is bounded by
\[
CS\int_{R_0}^\infty\frac{U_S(\log(t/b))+SW_S(\log(t/b))}{t^2}\,\dd t,
\]
which yields \eqref{eq:5-6} since $U_S$ and $W_S$ are decreasing.
For the derivative $\mathcal V_b K_s$, the integral of the term containing
$\mathcal V_b A$ is bounded by $CSb^2R_0^{-2}U_S(k_0)$. For the term
containing $F_s'(w)$, using \eqref{eq:5-8} again, we obtain the bound
\[
CS^2\int_{R_0}^\infty W_S(\log(t/b))\frac{\dd t}t\lesssim S^2U_S(k_0).
\]
Combining these two estimates, we obtain \eqref{eq:5-7}.
\end{proof}

\begin{lemma}[Variable enlargement and anisotropic cells]
\label{res:5-3}
Let $R=Q\times[a_0\e^{-r},a_0\e^r)$ be an admissible rectangle. We define
\begin{equation}
\label{eq:5-9}
V_S(r)=\max\{1,\min(r,\sqrt S)\},\qquad
E_R=D_0Q\times[a_0\e^{-D_0rV_S(r)},a_0\e^{D_0rV_S(r)}],
\end{equation}
where $D_0>12$ is a sufficiently large fixed constant. When $r<1$, we divide
$Q$ into $\lceil S\rceil$ intervals of equal length and the vertical interval
into $\lceil S\rceil$ intervals of equal Haar measure. When $r\ge1$, we make
the subdivisions in the same way, taking
\begin{equation}
\label{eq:5-10}
N_x(r)=\lceil1+SW_S(r)\rceil,\qquad N_v(r)=\lceil S\min(\sqrt r,\sqrt S)\rceil
\end{equation}
as the numbers of horizontal and vertical intervals, respectively.
Let $M_S(r)$ denote the total number of subrectangles obtained in this way.
Then
\begin{equation}
\label{eq:5-11}
\rho(E_R)=D_0^2V_S(r)\rho(R),\qquad M_S(r)V_S(r)\lesssim S^2.
\end{equation}
Moreover, for any $Y,Z$ in the same subrectangle, we have
\begin{equation}
\label{eq:5-12}
\int_{E_R^c}|K_s(X,Y)-K_s(X,Z)|\,\dd\rho(X)\lesssim S.
\end{equation}
\end{lemma}
\begin{proof}
By the definition of $E_R$, we have the equality in \eqref{eq:5-11}.
To estimate $M_S(r)V_S(r)$ for $r\ge1$, note that taking the ceilings
in \eqref{eq:5-10} only changes the bound by an absolute constant. Thus
\[
M_S(r)V_S(r)\lesssim S\min(\sqrt r,\sqrt S)V_S(r)+S^2W_S(r)\min(\sqrt r,\sqrt S)V_S(r).
\]
For $1\le r\le\sqrt S$, the two terms on the right-hand side are
$Sr^{3/2}\le S^2$ and $S^2$, respectively. For $\sqrt S\le r\le S$, they
are $S^{3/2}\sqrt r\le S^2$ and $S^{5/2}/r\le S^2$. Finally,
for $r\ge S$, they are $S^2$ and $S^{7/2}/r^2\le S^2$.
When $r<1$, the estimate follows directly from the definition of the
subdivision.

We now prove \eqref{eq:5-12}. By a left translation, we may assume that
the center of $R$ is $o$. When $r<1$, as in the proof of Lemma~\ref{res:4-3},
the distance from any point of $R$ to $E_R^c$ is at least $cr$. Since the
horizontal displacement and the change in the logarithm of the height
within each subrectangle are both $O(r/S)$, applying \eqref{eq:5-4}, we
obtain \eqref{eq:5-12}.

Now assume that $r\ge1$. We first consider $x\notin D_0Q$. Join $Y$ and
$Z$ by the same path as in the proof of Lemma~\ref{res:4-3}. For any
point $(y,b)$ on the path, we have $|x-y|\ge R_0\asymp\ell$,
$\e^{-r}\le b\le\e^r$ and $\log(R_0/b)\ge cr$. The derivatives of $y$ and
$\log b$ with respect to the path parameter are bounded in absolute value
by $\ell/N_x(r)$ and $2r/N_v(r)$, respectively. Applying \eqref{eq:5-6},
we see that the contribution from the horizontal derivative is bounded by
\[
\frac{CS}{N_x(r)}(U_S(r)+SW_S(r))\lesssim S,
\]
since $U_S(r)\le1$. Similarly, by \eqref{eq:5-7}, the contribution from
the vertical derivative is bounded by
\[
\frac{CS^2rU_S(r)}{N_v(r)}\lesssim S,
\]
where we have used $rU_S(r)=\min(\sqrt r,\sqrt S)$ and the fact that
the term containing $\mathcal V_b A$ gives a smaller bound. Note that
these estimates hold at every point on the path. Thus we do not need
to assume that the vertical displacement is small.

It remains to consider $x\in D_0Q$ and $a\notin[\e^{-H},\e^H]$, where
$H=D_0rV_S(r)$. When $a<\e^{-H}$, for any $Y\in R$ we have
\[
A(X,Y)\lesssim((x-y)^2+b^2)^{-1/2},\qquad w\ge\log(1/a)-r\ge c\log(1/a).
\]
Integrating first with respect to $x$, we have
$\int_{D_0Q}((x-y)^2+b^2)^{-1/2}\,\dd x\lesssim\log(1+\ell/b)\lesssim r$.
Thus, by \eqref{eq:5-8}, we obtain
\[
\int_{a<\e^{-H},\,x\in D_0Q}|K_s(X,Y)|\,\dd\rho\lesssim r\int_H^\infty\beta_S(t)\,\dd t\lesssim SrU_S(H)\lesssim S.
\]
For the last inequality, note that if $r\le\sqrt S$, then $H=D_0r^2$ and
$U_S(H)\le H^{-1/2}$. If $r\ge\sqrt S$, then $H=D_0r\sqrt S$ and
$U_S(H)\le\sqrt S/H$.

On the other hand, when $a>\e^H$, since $w\ge\log(a/b)$, we have
$A\le a^{-1}$. It follows that
\[
\int_{a>\e^H,\,x\in D_0Q}|K_s(X,Y)|\,\dd\rho\lesssim\ell\int_{\e^H}^\infty a^{-1}\beta_S(\log a-r)\frac{\dd a}{a}\lesssim S,
\]
where we have used $\ell\le\e^{8r}$ and $H\ge D_0r$. Replacing $Y$ by
$Z$, we obtain the same estimates. This completes the proof.
\end{proof}

\begin{proposition}
\label{res:5-4}
For $n=2$, we have
$\|L_2^{\i s}\|_{L^1(\dd\rho)\to L^{1,\infty}(\dd\rho)}\lesssim S$.
\end{proposition}
\begin{proof}
We apply Lemma~\ref{res:3-3} with $B=S$ and $V_R=V_S(r_R)$, taking the
subdivision of $R$ and the set $E_R$ as in Lemma~\ref{res:5-3}. It remains
to compare $V_R$ with $V_{R'}$, where $R'$ is the parent of $R$. By
\eqref{eq:3-3}, in dimension two we have $r_R\le r_{R'}\le3r_R$. Since
$V_S$ is nondecreasing and $V_S(ct)\le cV_S(t)$ for $c\ge1$, we obtain
$V_{R'}\le3V_R$. Combining this with \eqref{eq:group-imaginary-power-l2},
\eqref{eq:5-11} and \eqref{eq:5-12}, we see that all the conditions in
Lemma~\ref{res:3-3} are satisfied.

In this case, the stopping condition in the proof of Lemma~\ref{res:3-3}
amounts to choosing the maximal rectangles $R$ satisfying
\begin{equation}
\label{eq:5-13}
\frac1{\rho(R)}\int_R|f|\,\dd\rho>\lambda V_S(r_R)/S.
\end{equation}
For this choice of rectangles, the three estimates in that proof become
\[
\|G\|_2^2\lesssim\lambda S\|f\|_1,\qquad
\lambda\rho(E)\lesssim S\|f\|_1,\qquad
\int_{E^c}|L_2^{\i s}(f-G)|\,\dd\rho\lesssim S\|f\|_1.
\]
Thus, although the enlargement of $R$ depends on $r_R$, the three
estimates above give the desired upper bound $CS$.
\end{proof}

\section[Proof of Theorem 1.1: Lower estimate]{Proof of Theorem~\ref{res:1-1}: Lower estimate}
\label{sec:lower}
In this section, we obtain the lower estimate in Theorem~\ref{res:1-1}
by comparing the weak type $(1,1)$ norm of $L_n^{\i s}$ with that of
$(-\Delta_{\R^n})^{\i s}$. More precisely, we have the following result.
\begin{proposition}
\label{res:6-1}
For $n\ge2$ and any $s\in\R$, we have
\begin{equation}
\label{eq:6-1}
\|L_n^{\i s}\|_{1\to1,\infty}\ge\|(-\Delta_{\R^n})^{\i s}\|_{1\to1,\infty}\gtrsim_n(1+|s|)^{n/2}.
\end{equation}
\end{proposition}
\begin{proof}
We begin with the first inequality in \eqref{eq:6-1}.
For $\epsilon>0$, let $H_\epsilon=\{(y,t)\in\R^n:t>-1/\epsilon\}$ and
write $a_\epsilon(t)=1+\epsilon t$. Making the change of variables
$(x,a)=(\epsilon y,1+\epsilon t)$ about the identity $o$, we have
$\dd\rho(x,a)=\epsilon^n\dd y\,\dd t/a_\epsilon(t)$. Thus we can define
a unitary operator $U_\epsilon$ from $L^2(H_\epsilon,\dd y\,\dd t)$ onto
$L^2(G_n,\rho)$ by
\[
(U_\epsilon f)(\epsilon y,a_\epsilon(t))=\epsilon^{-n/2}a_\epsilon(t)^{1/2}f(y,t).
\]
Let $A_\epsilon=\epsilon^2U_\epsilon^{-1}L_nU_\epsilon$ on $L^2(H_\epsilon)$
and extend $A_\epsilon$ to $L^2(\R^n)$ by setting it equal to zero on the
orthogonal complement of $L^2(H_\epsilon)$. By \eqref{eq:1-2}, on
$C_c^\infty(H_\epsilon)$ we have
\[
A_\epsilon=-\bigl(a_\epsilon(t)\partial_t+\epsilon/2\bigr)^2-a_\epsilon(t)^2\Delta_y.
\]
Here, in defining $A_\epsilon^{\i s}$, we take the value of the multiplier
at $0$ to be $1$. Write $A_0=-\Delta_{\R^n}$. For any
$g\in C_c^\infty(\R^n)$, we have $\operatorname{supp}g\subset H_\epsilon$
for sufficiently small $\epsilon$. It follows from the above expression
that $\|(A_\epsilon-A_0)g\|_2\to0$ as $\epsilon\to0$. Taking $h=(A_0+1)g$
and using $\|(A_\epsilon+1)^{-1}\|_{2\to2}\le1$, we obtain
\[
(A_\epsilon+1)^{-1}h-g=(A_\epsilon+1)^{-1}(A_0-A_\epsilon)g\longrightarrow0.
\]
Since $C_c^\infty(\R^n)$ is a core for $A_0$, the set
$(A_0+1)C_c^\infty(\R^n)$ is dense in $L^2(\R^n)$. Thus the uniform
bound on the resolvents implies that $(A_\epsilon+1)^{-1}$ converges
strongly to $(A_0+1)^{-1}$. Approximating a continuous function on $[0,1]$
by polynomials, we obtain the same convergence for continuous functions
of the resolvents.

To obtain the convergence of the imaginary powers, take
$\chi\in C_c((0,\infty))$ with $0\le\chi\le1$. Note that both
$\chi(\lambda)$ and $\chi(\lambda)\lambda^{\i s}$, regarded as functions
of $(1+\lambda)^{-1}$, extend continuously to $[0,1]$. By the above
discussion, $\chi(A_\epsilon)$ and $\chi(A_\epsilon)A_\epsilon^{\i s}$
converge strongly to $\chi(A_0)$ and $\chi(A_0)A_0^{\i s}$, respectively.
In particular, for every $f\in L^2(\R^n)$,
\[
\|(1-\chi(A_\epsilon))f\|_2\longrightarrow\|(1-\chi(A_0))f\|_2.
\]
Since the spectral projection of $A_0$ at $0$ is zero, for a given $f$
we can make the right-hand side arbitrarily small by taking $\chi$ equal
to $1$ on a sufficiently large compact subinterval of $(0,\infty)$.
On the other hand, both $A_\epsilon^{\i s}$ and $A_0^{\i s}$ are unitary
on $L^2(\R^n)$. Applying these estimates to the terms with $1-\chi$ and
using the convergence of the terms with $\chi$, we obtain
\begin{equation}
\label{eq:6-2}
A_\epsilon^{\i s}f\longrightarrow A_0^{\i s}f\quad\text{in }L^2.
\end{equation}
Now let $f\in C_c^\infty(\R^n)$. By \eqref{eq:6-2}, we can take a sequence
$\epsilon\to0$ along which $A_\epsilon^{\i s}f$ converges to $A_0^{\i s}f$
almost everywhere. For sufficiently small $\epsilon$, $f$ is supported in
$H_\epsilon$, and on $L^2(H_\epsilon)$ we have
$A_\epsilon^{\i s}=\epsilon^{2\i s}U_\epsilon^{-1}L_n^{\i s}U_\epsilon$.
For any $\lambda>0$, applying the weak type $(1,1)$ estimate for $L_n^{\i s}$
to $U_\epsilon f$ at the level $\epsilon^{-n/2}\lambda$ and changing
variables, we obtain
\[
\lambda\int_{H_\epsilon}\mathbf1_{\{a_\epsilon^{1/2}|A_\epsilon^{\i s}f|>\lambda\}}\,\frac{\dd y\,\dd t}{a_\epsilon}
\le \|L_n^{\i s}\|_{1\to1,\infty}
\int_{H_\epsilon}a_\epsilon^{-1/2}|f|\,\dd y\,\dd t .
\]
Notice that $a_\epsilon(t)$ converges to $1$ pointwise and that the
convergence is uniform on the support of $f$. For almost every $(y,t)$
with $|A_0^{\i s}f(y,t)|>\lambda$, the characteristic function on the left
is equal to $1$ for all sufficiently small $\epsilon$ in the above sequence.
Thus, by Fatou's lemma, we have
\[
\lambda|\{|A_0^{\i s}f|>\lambda\}|\le\|L_n^{\i s}\|_{1\to1,\infty}\|f\|_1.
\]
By density, we obtain the first inequality in \eqref{eq:6-1}.

We next give a direct proof of the second inequality in \eqref{eq:6-1}.
For $s\ne0$, applying the Mellin transform to the heat kernel on $\R^n$,
we see that the kernel of $(-\Delta_{\R^n})^{\i s}$ away from the origin
is given by
\[
k_{n,s}^{\mathrm E}(z)=c_{n,s}|z|^{-n-2\i s},\qquad
c_{n,s}=4^{\i s}\uppi^{-n/2}\frac{\Gamma(n/2+\i s)}{\Gamma(-\i s)}.
\]
Let $\{\phi_j\}$ be a smooth nonnegative approximate identity of integral
one with supports shrinking to the origin. For each $z\ne0$,
$(-\Delta_{\R^n})^{\i s}\phi_j(z)$ converges to $k_{n,s}^{\mathrm E}(z)$.
Applying Fatou's lemma again, we have
\begin{equation}
\label{eq:6-3}
\|(-\Delta)^{\i s}\|_{1\to1,\infty}\ge\|k_{n,s}^{\mathrm E}\|_{1,\infty}=v_n|c_{n,s}|,
\end{equation}
where $v_n$ denotes the volume of the unit ball in $\R^n$. By Stirling's
formula, $|c_{n,s}|\asymp_n |s|^{n/2}$ for sufficiently large $|s|$.
Moreover, $|c_{n,s}|$ is continuous and has a positive minimum on every
nonempty compact set which does not contain $0$.

It remains to consider the case when $|s|$ is sufficiently small. Let
$E\subset\R^n$ be a measurable set with $0<|E|<\infty$. By the spectral
theorem and the dominated convergence theorem, we have
$(-\Delta)^{\i s}\mathbf1_E\to\mathbf1_E$ in $L^2(\R^n)$ as $s\to0$.
Thus, for sufficiently small $|s|$, there exists a subset of $E$ of measure
at least $|E|/2$ on which $|(-\Delta)^{\i s}\mathbf1_E|\ge1/2$.
Taking $\lambda=1/4$ in the definition of the weak type $(1,1)$ norm,
we obtain a lower bound of $1/8$. This completes the proof.
\end{proof}

\begin{proof}[Proof of Theorem~\ref{res:1-1}]
For $s\ne0$, applying Proposition~\ref{res:4-4} for $n\ge3$ and
Proposition~\ref{res:5-4} for $n=2$, we obtain the upper estimate in
\eqref{eq:1-3}. When $s=0$, the upper estimate follows from $L_n^0=I$.
Combining this with Proposition~\ref{res:6-1}, we obtain \eqref{eq:1-3}
for every $n\ge2$ and $s\in\R$. Here the constants depend only on $n$
and the fixed choices of the dyadic grid and the enlargements.
The proof is complete.
\end{proof}

\appendix
\section{Failure of the fixed enlargement estimate for equal subdivisions in dimension two}
In Section~\ref{sec:upper-two}, we enlarged the vertical interval of a
rectangle according to its logarithmic half-height. To see why we make
such a choice in \eqref{eq:5-9}, we give an example in dimension two.
We show that if we use the fixed enlargement in Lemma~\ref{res:4-3} and
divide each side into $N\asymp S$ parts as in that lemma, the integral of
the absolute value of the kernel difference can be as large as a constant
times $S^{3/2}$. This example concerns the kernel estimate used in the
proof of the upper bound.

Let $c_{3,s}=4^{\i s}\uppi^{-3/2}\Gamma(3/2+\i s)/\Gamma(-\i s)$ and
write $r=r((x,a),o)$. Taking $m=1$ in \eqref{eq:2-4} and replacing the
variable of integration by $r+t$, we have
\[
k_{2,s}(x,a)=2c_{3,s}a^{-1/2}\e^{-r/2}r^{-2-2\i s}J_s(r),
\]
where
\[
J_s(r)=\int_0^\infty(1+t/r)^{-2-2\i s}(\e^t-1)^{-1/2}(1-\e^{-2r-t})^{-1/2}\,\dd t.
\]
Note that $\int_0^\infty(\e^t-1)^{-1/2}\,\dd t=\uppi$ and
$\int_0^\infty t(\e^t-1)^{-1/2}\,\dd t<\infty$. Using
$|(1+t/r)^{-2-2\i s}-1|\lesssim St/r$ and
$(1-\e^{-2r-t})^{-1/2}=1+O(\e^{-2r})$ for $r\ge1$ and $t\ge0$, we obtain
\begin{equation}
\label{eq:A-1}
|J_s(r)-\uppi|\lesssim S/r+\e^{-2r},\qquad r\ge1.
\end{equation}
Now let $s\to+\infty$ and take any integer $N=N(s)\asymp S$. Choose an
integer $k$ such that $R=k\log2/2\in[S^2,S^2+1]$ and put
$\ell=2^k=\e^{2R}$. Then $[0,\ell)\times[\e^{-R},\e^R)$ is an admissible
rectangle. We divide it into $N^2$ subrectangles of equal Haar measure
as in Lemma~\ref{res:4-3}. The two points
\[
Y=(y,1),\quad Z=(z,1),\qquad y=\ell/(4N),\quad z=3\ell/(4N)
\]
belong to the same subrectangle, where we take all the intervals to be
closed on the left and open on the right. Write
$\delta=z-y=\ell/(2N)$. For any fixed $D_0\ge1$, define
\[
\Omega=\{(y+t,a):1\le t\le\e^{R/2},\quad \e^{-(D_0+2)R}\le a\le\e^{-(D_0+1)R}\}.
\]
Since $a<\e^{-D_0R}$ on $\Omega$, this set is contained in the complement
of the fixed enlargement. For $X=(y+t,a)\in\Omega$, by
\eqref{eq:group-hyperbolic-distance} we have
\[
r(X,Y)\asymp_{D_0}R\gg S,\qquad a^{-1/2}\e^{-r(X,Y)/2}\asymp t^{-1}.
\]
For $Z$, note that $t/\delta\le2N\e^{-3R/2}\to0$ uniformly on $\Omega$.
Hence $|x-z|=\delta-t\asymp\delta$. Using the same distance formula,
we have $r(X,Z)\asymp_{D_0}R$ and
$a^{-1/2}\e^{-r(X,Z)/2}\lesssim\delta^{-1}$. By \eqref{eq:A-1},
both $J_s(r(X,Y))$ and $J_s(r(X,Z))$ tend to $\uppi$ uniformly on
$\Omega$. It follows that
$|K_s(X,Z)|/|K_s(X,Y)|\lesssim_{D_0}t/\delta$. In particular,
$|K_s(X,Z)|\le |K_s(X,Y)|/2$ for $S$ sufficiently large. Thus
\[
|K_s(X,Y)-K_s(X,Z)|\ge c_{D_0}\frac{|c_{3,s}|}{tR^2}
\]
for all $X\in\Omega$. Integrating the above inequality with respect to
$\dd\rho(X)=\dd t\,\dd a/a$, we get $R/2$ from the integral of $\dd t/t$
and $R$ from that of $\dd a/a$. These two factors cancel $R^{-2}$ up to
a constant. Thus, by Stirling's formula, we obtain
\[
\int_\Omega|K_s(X,Y)-K_s(X,Z)|\,\dd\rho(X)\gtrsim_{D_0}|c_{3,s}|\asymp S^{3/2}.
\]
This shows that the integral in question cannot be bounded by $CS$ with
$C$ independent of $s$. For the same rectangles, the logarithmic
half-height of the enlargement defined in \eqref{eq:5-9} is
$D_0R\sqrt S$. As we have seen in Section~\ref{sec:upper-two}, by choosing
the level in \eqref{eq:5-13} and using \eqref{eq:5-11}, we can still
obtain the weak type $(1,1)$ estimate of order $S$.

\end{document}